\documentclass{birkjour}
 \newtheorem{thm}{Theorem}[section]
 
 \newtheorem{lem}[thm]{Lemma}
 \newtheorem{prop}[thm]{Proposition}
 \theoremstyle{definition}
 
 \theoremstyle{remark}
 \newtheorem{rem}[thm]{Remark}
 
 \numberwithin{equation}{section}
\usepackage{bbm}
\usepackage{amsmath}
\usepackage{amsfonts}
\usepackage{amssymb}
\usepackage{amsthm}
\usepackage{color}
\usepackage{graphicx}

\begin{document}

%
%
%
%
%
%
%
%
%

\title[Dimension-free estimates for maximal functions]
 {Dimension-free estimates for Stein's maximal functions }

\author{{Panwang Wang and Xudong Nie* }}

\address{
Department of Mathematics
and Physics\\
Shijiazhuang Tiedao University\\
Shijiazhuang 050043\\
P.R. China}
\email{wangpw@stdu.edu.cn}
\email{nxd2016@stdu.edu.cn}

\thanks{*Corresponding author.\\This is the accepted manuscript of an article to appear in Filomat.}

\subjclass{ 42B20, 42B35}

\keywords{ dimension-free estimate, maximal functions}

\date{January 1, 2004}

\begin{abstract}
We mainly study the dimension-free $L^p$-inequalities
 of Stein's maximal functions ${M}^{\alpha}$.
We prove that there is a constant $C_{p,\alpha}$  such that
$$
\left\|{M}^{\alpha}f\right\|_{L^p(\mathbb{R}^{d})}\leq C_{p,\alpha}\|f\|_{L^p(\mathbb{R}^{d})}
$$
for $3/2<p\leq2$, ${\rm{Re}}\,\alpha>\frac{3-d}{2}$,
where $C_{p,\alpha}$ is a constant which may depend on
$p$ and $\alpha$,  but not explicitly on the dimension
$d\geq3$.
\end{abstract}
\maketitle

\section{Introduction}

In this paper, we study the dimension-free estimate for generalized spherical maximal means.
Stein \cite{Stein Spherical} considered the generalized spherical maximal means
${M}^{\alpha}f(x)=\sup_{t>0}|A^{\alpha}_tf(x)|$ of order $\alpha$, where
\begin{equation}
A^{\alpha}_tf(x)=\frac{\Gamma(\frac{d}{2}+\alpha)}{\pi^{\frac{d}{2}}}\frac{1}{\Gamma(\alpha)}\int_{|y|\leq1}(1-|y|^2)^{\alpha-1}f(x-ty)dy. \nonumber
\end{equation}
These means are priori only defined for $\alpha>0$, but the definition of $A^{\alpha}_tf$
can be extended to $\alpha\in \mathbb{C}$.
We write spherical function
$$A^{\alpha}_tf(x)=\frac{\Gamma(\frac{d}{2}+\alpha)}{\pi^{\frac{d}{2}}}f*m_{\alpha,t}(x)$$
 where
$m_{\alpha,t}(x)=t^{-d}m_{\alpha}(t^{-1}x)$ and
$$m_{\alpha}(x)=\frac{1}{\Gamma(\alpha)}(1-|x|^2)^{\alpha-1}_{+},$$
where $(r)_{+}=$ max$\{0,r\}$ for $r\in \mathbb{R}$. It follows by \cite[p.171]{Stein-Weiss} and \cite[Appendix]{SCJJ}
that the Fourier transform of $m_{\alpha}$ is given by
$$\widehat{m}_{\alpha}(\xi)=\pi^{-\alpha+1}|\xi|^{-d/2-\alpha+1}J_{d/2+\alpha-1}(2\pi|\xi|),$$
here $J_{\beta}$ denotes the Bessel function of order $\beta$. Re\,$\alpha\leq 0$ is allowed in the Bessel functions by
means of analytic continuation, the definition of $A^{\alpha}_tf$
can be extended to $\alpha\in \mathbb{C}$ via the Fourier transform $\widehat{A^{\alpha}_tf}(\xi)=\frac{\Gamma(\frac{d}{2}+\alpha)}{\pi^{\frac{d}{2}}}\widehat{m}_{\alpha}(t\xi)\widehat{f}(\xi)$.
We know that $\widehat{m}_{\alpha}(0)=\int_{\mathbb{R}^d}m_{\alpha}(x)dx=\frac{\pi^{\frac{d}{2}}}{\Gamma(\frac{d}{2}+\alpha)}$
 and $\widehat{m}_{\alpha}(\xi)$ is smooth near the origin from  \cite{Stein Spherical}.
In \cite[Theorem 2]{Stein Spherical}, Stein showed that
\begin{equation}
\left\|M^{\alpha}f\right\|_{L^p(\mathbb{R}^{d})}
\leq \mathcal{C}(d,p,\alpha)\left\|f\right\|_{L^p(\mathbb{R}^{d})}
\end{equation}
if
\begin{equation}\label{1.2}
{\rm{Re}}\,\alpha>1-d+\frac{d}{p} \,{\rm{and}}\,\,1<p\leq 2
\end{equation}
or
\begin{equation}\label{1.3}
{\rm{Re}}\,\alpha>\frac{2-d}{p} \,{\rm{and}}\,\,2\leq p\leq \infty.
\end{equation}
The inequalities in (\ref{1.2}) are sharp, as has been pointed in
\cite[Chapter \textrm{2}]{ Stein polynomial maximal} and \cite{Stein Spherical}.
Stein's result has opened the way and Mockenhaupt, Seeger and Sogge \cite{MSS} improved the range
of $p$ in (\ref{1.3}). Miao, Yang and Zheng improved (\ref{1.3}) to
\begin{equation}
{\rm{Re}}\,\alpha>\frac{1-d}{4}+\frac{3-d}{2p}  \,{\rm{and}}\,\,2< p\leq \frac{2d+2}{d-1} \nonumber
\end{equation}
or
\begin{equation}
{\rm{Re}}\,\alpha>\frac{1-d}{p} \,{\rm{and}}\,\,\frac{2d+2}{d-1}\leq p\leq \infty\nonumber
\end{equation}
by the Bourgain-Demeter $\ell^2$ decoupling theorem \cite{BD}. For $p\geq2$, the necessary condition for (\ref{1.3}) to hold, provided by
Liu,  Shen, Song and Yan\cite{LSSY}:
\begin{equation}
{\rm{Re}}\,\alpha>\max\{\frac{1}{p}-\frac{d-1}{2},-\frac{d-1}{p}\},  \,{\rm{when}}\,\, 2< d \nonumber
\end{equation}
and
\begin{equation}
{\rm{Re}}\,\alpha>\max\{\frac{1}{p}-\frac{1}{2},-\frac{1}{p}\} ,\,{\rm{when}}\,\,d=2.\nonumber
\end{equation}
Nowak, Roncal and Szarek \cite{NRS} showed the
optimal conditions for generalized spherical maximal means on the radial functions.

In the case $\alpha=1$, ${M}^{1}$ is the standard Hardy-Littlewood maximal operator associated with Euclidean balls.
For $p\in (1,\infty]$, let $G$ be a central symmetric convex set and $\mathcal{C}(d,G)>0$ be the
best constant such that
\begin{equation}
\left\|{M}^{1}f\right\|_{L^p(\mathbb{R}^{d})}
\leq \mathcal{C}(d,G)\left\|f\right\|_{L^p(\mathbb{R}^{d})}
\end{equation}
holds for every $f\in L^p(\mathbb{R}^d)$.
Stein \cite{{St square function}}  pointed that if $G$ is the Euclidean ball $B^2$, then $\mathcal{C}(d,B^2)$
is bounded independently of the dimension $d$ for every $p\in(1,\infty]$.
The dimension-free estimate for maximal function associated to general convex body was first studied by Bourgain.
He \cite{Bour p=2,Bour p=p} pointed that $\mathcal{C}_p(d,G)$ is bounded by an absolute constant, which is independent of the underlying convex symmetric body $G\subset\mathbb{R}^{d}$ for $\frac32<p\leq\infty$.
At the same time, Carbery \cite{Carbery} introduced an almost orthogonality principle to prove the same results independently.
Later, M\"{u}ller \cite{Muller} showed that $\mathcal{C}(p,n)$ has an upper bound
independent of dimension
for the  $q-$balls $B^q$, $q\in[1,\infty)$ and
 Bourgain \cite{Bourgain cube} proved the same result for the cube $B^{\infty}$.
In recent years, Mathematicians pay their attention to
the discrete Hardy-Littlewood maximal functions.
Bourgain, Mirek, Stein and Wr\'{o}bel  \cite{BMS continuous discrete,BMS discrete ball,BMS discrete cube,Mirek1} proved the dimension-free estimates of discrete Hardy-Littlewood
maximal operator defined over ball,cube and sphere.
For more about  dimension-free estimates, see also
\cite{He,Mirek,Nie1,Nie2,Nie3,Nie4}.

A natural question arises: For a certain range of $\alpha$ mentioned above,
respectively, is $\mathcal{C}_p(d,G)$ independent of dimension $d$? The main purpose of
this paper is to answer the above question. To be more precise,  we state the following theorems.
\begin{thm}\label{T1}
For $1<p\leq \infty$ and ${\rm{Re}}\,\alpha>\frac{3-d}{2}$, there is a constant $C_{p,\alpha}$
such that
\begin{equation}
\left\|
\sup_{n\in\mathbb{Z}}|A_{2^n}^{\alpha}f|
\right\|_{L^p(\mathbb{R}^{d})}
\leq C_{p,\alpha}\left\|f\right\|_{L^p(\mathbb{R}^{d})}\nonumber
\end{equation}
for $d\geq3$.
\end{thm}
\begin{thm}\label{TH2}
For $\frac32<p\leq 2$ and ${\rm{Re}}\,\alpha>\frac{3-d}{2}$, there is a constant $C_{p,\alpha}$
such that
\begin{align*}
  \left\|
M^{\alpha}f
\right\|_{L^p(\mathbb{R}^{d})}
\leq C_{p,\alpha}\|f\|_{L^p(\mathbb{R}^{d})}
\end{align*}
for $d\geq3$.
\end{thm}
\begin{rem}
By interpolation theorem, Theorem \ref{TH2} can be expanded to the scope of Figure 1.
\end{rem}
\begin{figure}[htbp]
    \centering
    \includegraphics[width=5.6cm,height=5cm]{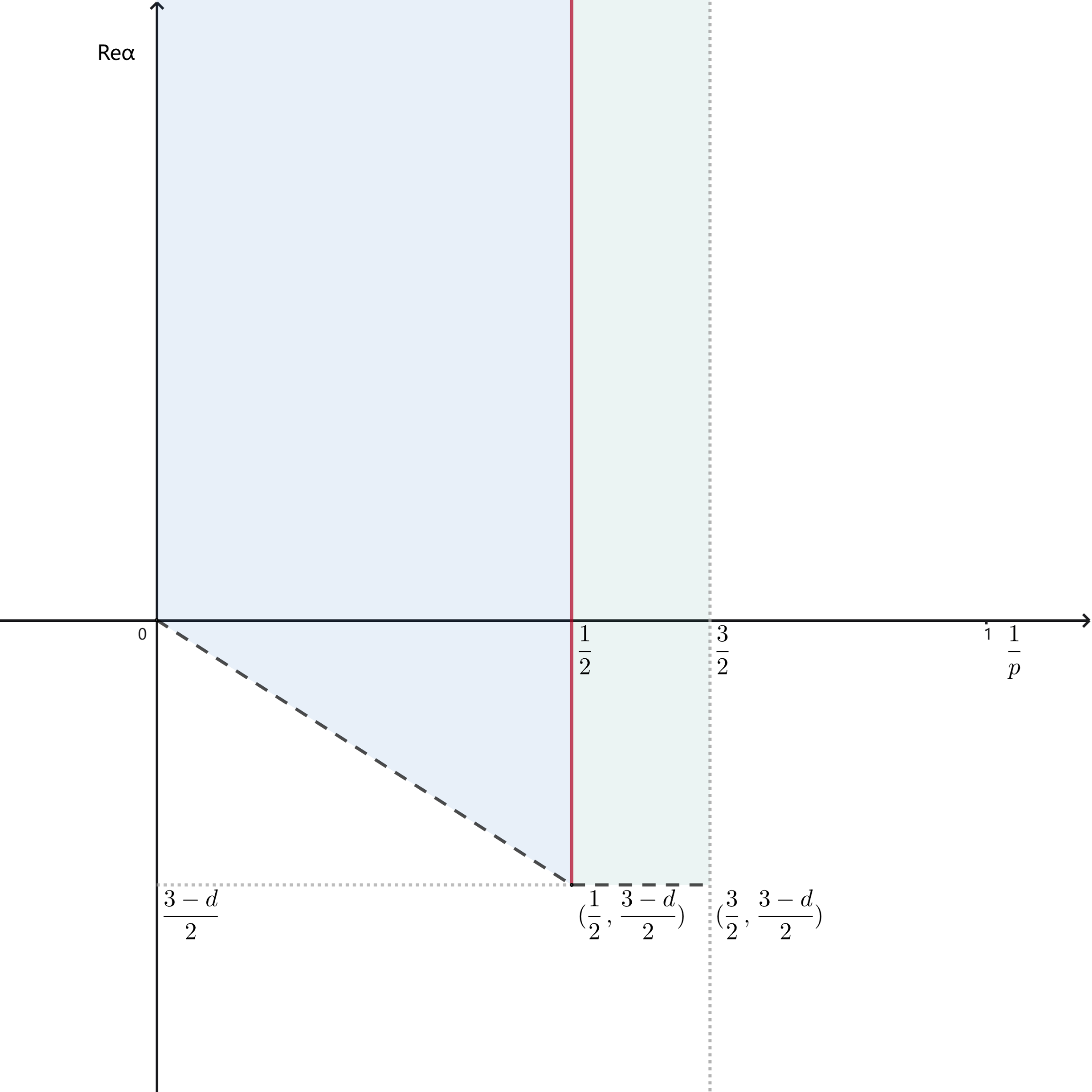}
    \caption{Extending}
    \end{figure}
\section{Preliminaries and Lemmas}
In this section, we will show some useful lemmas.
Throughout the paper,
we use $A\lesssim B$ to mean that
there is an absolute constant $C>0$ such that
$A\leq CB$
and use $A\thicksim B$ to mean that
there are two absolute constants such that
$
cB\leq A\leq CB.
$
Moreover, $A\lesssim_LB$ means that there is a constant $C(L)>0$
depending on $L$ such that $A\leq C(L)B$.

In this paper, we mainly use an almost orthogonality principle from \cite{Carbery} to prove the main result.
Let $(T_t:t\in U)$ be a family of linear operators
for some index set $U\subset(0,\infty)$.
Denote $T_*f=\sup_{t\in U}|T_tf|$.
\begin{prop}\label{Pro1}
Let $(T_t:t\in U)$ be a family of linear operators defined on
$\cup_{1\leq p\leq \infty}L^p(\mathbb{R}^{d})$
for some index set $U\subset(0,\infty)$.
Suppose that $T_t=M_t-H_t$ for each $t\in U$,
where $M_t$, $H_t$ are positive linear operators.
Assume that the following conditions are satisfied.

(i)For every $p\in(1,2]$ we have
\begin{align}\label{2.10}
  \left\|H_{*,U_k}\right\|_{L^p(\mathbb{R}^{d})\rightarrow L^p(\mathbb{R}^{d})}<\infty,
\end{align}
where $U_k=[a_k,a_{k+1}]\cap U$
and $(a_k:k\in \mathbb{Z})\subset(0,\infty)$ is a lacunary sequence obeying
$$
1<a\leq \frac{a_k}{a_{k-1}}\leq a^2.
$$

(ii)There is $p_0\in(1,2)$ with the property that for every $p\in(p_0,2]$
we have
$$
\sup_{k\in\mathbb{Z}}\left\|T_{*,U_k}\right\|_{L^p(\mathbb{R}^{d})\rightarrow L^p(\mathbb{R}^{d})}<\infty
$$

(iii) There exists a sequence $(b_j:j\in\mathbb{Z})$ of positive numbers
so that $\sum_{j\in\mathbb{Z}}b_j^{\rho}=B_{\rho}<\infty$ for every $\rho>0$.
Moreover, for every $j\in\mathbb{Z}$ we have
\begin{align}\label{2.20}
   \sup_{\|f\|_{L^2(\mathbb{R}^{d})\leq 1}}
\left\|
\sup_{k\in\mathbb{Z}}\sup_{t\in U_k}\left|T_tS_{j+k}f\right|
\right\|_{L^2(\mathbb{R}^d)}\leq b_j,
\end{align}
where $(S_k:k\in\mathbb{Z})$ is the resolution of identity satisfying
$$
f=\sum_{k\in\mathbb{Z}}S_kf
$$
and
\begin{align}\label{2.30}
  \left\|
\left(\sum_{j}|S_jf|^2\right)^{\frac12}
\right\|_{L^p\left(\mathbb{R}^{d}\right)}\leq C_pa\|f\|_{L^p(\mathbb{R}^{d})}
\end{align}
for all $p\in(1,\infty)$.
Then for every $p\in(p_0,2]$, there exists a constant $\textbf{C}_p$ such that
$$
\left\|
\left(\sum_{j\in\mathbb{Z}}\sup_{t\in U_k}|T_kf|^2\right)^{\frac12}
\right\|_{L^{p}(\mathbb{R}^{d})}\leq \textbf{C}_p\|f\|_{L^p(\mathbb{R}^{d})}.
$$
$\textbf{C}_p$ depends on the parameters $p,p_0,\rho,B_{\rho}$, the quantities (\ref{2.10}), (\ref{2.20}) and $a$ and $C_{p}$ in (\ref{2.30}).
Therefore, $\textbf{C}_p$ is independent of $d$ as long as the underlying parameters do not depend on dimension.
\end{prop}

{\cite[Chapter III, p.65]{Stein littlewood-paley} introduced the definition of a  symmetric diffusion semigroup,} the authors showed a Littlewood-Paley inequality which
has a dimension-free estimate.
\begin{lem}\label{semigroup}
Let $(X,\mathcal{B}(X),\mu)$ be a $\sigma-$finite measure space,
and $(T_t)_{t\geq0}$ be a strongly continuous semigroup on $L^2(X)$,
which maps $L^1(X)+L^{\infty}(X)$ to itself for every $t\geq 0$.
We say that $(T_t)_{t\geq0}$ is a symmetric diffusion semigroup,
if it satisfies for all $t\geq0$ the following conditions:

(i) Contraction property: for all $p\in[1,\infty]$ and
$f\in L^p(X)$ we have $\|T_tf\|_{L^p(X)}\leq\|f\|_{L^p(X)}$.

(ii) Symmetry property: each $T_t$ is a self-adjoint operator on $L^2(X)$.

(iii) Positivity property: $T_tf\geq0$, if $f\geq0$.

(iv) Conservation property: $T_t1=1$.\\
Then for $1<p\leq\infty$, we have
$$
\left\|\sup_{t>0}|T_tf|\right\|_{L^p(d\mu)}\leq C_p\|f\|_{L^p(d\mu)}.
$$
\end{lem}
Let $P_t$ $(t>0)$ be the Poisson-semigroup on $\mathbb{R}^d$ satisfying
$\widehat{P_t}(\xi)=e^{-2\pi t\frac{|\xi|}{\sqrt{d}}}$.
By Lemma \ref{semigroup}, for every $p>1$, there exists a constant $C_p$ independent of dimension $d$, such that
\begin{equation}\label{2.1}
    \left\|\sup_{t>0}|P_t*f|\right\|_{L^p(\mathbb{R}^d)}\leq C_p
\|f\|_{L^p(\mathbb{R}^d)}
\end{equation}
for all $p>1$.
Moreover, if we let
$$
S_j
=P_{2^{j-1}}-P_{2^j},
$$
 it can be deduced by (\ref{2.1}) that we can find a constant $C_p$ independent of $d$
such that
\begin{equation*}
\left\|\left(\sum_{j\in \mathbb{Z}}
\left|S_jf\right|^2\right)^{\frac12}
\right\|_{L^p(\mathbb{R}^{d})}
\leq C_p\left\|f\right\|_{L^p(\mathbb{R}^{d})},
\end{equation*}
for {$1<p< \infty$}.

Using our construction and by Proposition \ref{Pro1},
the key ingredient of the proof of main theorem will be the following inequality
which can be found in \cite{BMS continuous discrete}.
\begin{lem}\label{keyingredient}
For every $n\in\mathbb{N}_0$, $r>1$ and every continuous function
${a}:[2^n,2^{n+1}]\rightarrow \mathbb{C}$, we have
\begin{eqnarray*}
&&\nonumber\sup_{2^n\leq t<2^{n+1}}
\left|a(t)-a(2^n)\right|\\
&\leq& 2^{1-\frac1r}
\sum_{0\leq l\leq n}
\left(\sum_{k=0}^{2^l-1}
\left|a\left(2^n+2^{n-l}(k+1)\right)
-a\left(2^n+2^{n-l}k\right)\right|^r
\right)^{\frac1r}.
\end{eqnarray*}
\end{lem}
\section{The proof of theorem \ref{T1} }

By interpolation theorem, we just prove the case $1<p\leq2$.
We recall the integral representation of the Bessel function
\begin{align*}
    J_{\beta}(r)=\frac{(\frac{r}{2})^{\beta}}{\Gamma(\beta+\frac12)\sqrt{\pi}}\int_{-1}^{1}e^{i rs}(1-s^2)^{\frac{2\beta-1}{2}}ds,
\end{align*}
where Re\,$\beta>-\frac12$, $r\geq 0$.

Set $\widehat{\mathfrak{m}}_{\alpha}(\xi)=\frac{\Gamma(\frac{d}{2}+\alpha)}{\pi^{\frac{d}{2}}}\widehat{m}_{\alpha}(\xi)$.
Obviously, $\widehat{\mathfrak{m}}_{\alpha}(0)=1$.
Now we estimate $\widehat{\mathfrak{m}}_{\alpha}(\xi)$.
Firstly, for Re\,$\alpha>\frac{3-d}{2}$, when $|\xi|$ is large enough, we have
\begin{eqnarray}\label{mequ1}
|\widehat{\mathfrak{m}}_{\alpha}(\xi)|&=&\left|\frac{\Gamma\left(\frac{d}{2}+\alpha\right)}{
\pi^{\frac{1}{2}}\Gamma\left(\frac{d-1}{2}+\alpha\right)}\cdot
\frac{1}{2\pi |\xi|}
\int_{-1}^{1}e^{-2\pi i s|\xi|}\frac{d}{ds}(1-s^2)^{\frac{d-3}{2}+\alpha}ds\right|
\nonumber\\
&\leq&\left|\frac{\Gamma\left(\frac{d}{2}+\alpha\right)}{
\pi^{\frac{1}{2}}\Gamma\left(\frac{d-1}{2}+\alpha\right)}\cdot
\frac{1}{2\pi |\xi|}\int_{-1}^{1}\frac{d}{ds}(1-s^2)^{\frac{d-3}{2}+Re\,\alpha}ds\right|
\nonumber\\
&\leq& C_{\alpha}d^{\frac12}|\xi|^{-1}.
\end{eqnarray}
For Re\,$\alpha>\frac{1-d}{2}$, when $|\xi|$ is small enough, we obtain
\begin{eqnarray}\label{mequ2}
\left|\widehat{\mathfrak{m}}_{\alpha}(\xi)-1\right|&=&\left|\frac{\Gamma\left(\frac{d}{2}+\alpha\right)}{
\pi^{\frac{1}{2}}\Gamma\left(\frac{d-1}{2}+\alpha\right)}
\int_{-1}^{1}\left(e^{-2\pi i s|\xi|}-1\right)(1-s^2)^{\frac{d-3}{2}+\alpha}ds\right|\nonumber\\
&\leq&\left|\frac{\Gamma\left(\frac{d}{2}+\alpha\right)}{
\pi^{\frac{1}{2}}\Gamma\left(\frac{d-1}{2}+\alpha\right)}\cdot
2\pi|\xi|\int_{-1}^{1}|s|(1-s^2)^{\frac{d-3}{2}+Re \alpha}ds\right|\nonumber\\
&=&\left|\frac{\Gamma\left(\frac{d}{2}+\alpha\right)}{
\pi^{\frac{1}{2}}\Gamma\left(\frac{d-1}{2}+\alpha\right)}\cdot
2\pi|\xi|\frac{1}{\frac{d}{2}+Re \alpha-\frac{1}{2}}\right|\nonumber\\
&\leq& C_{\alpha}d^{-\frac12}|\xi|.
\end{eqnarray}

At last, for Re\,$\alpha>\frac{3-d}{2}$, we get
\begin{eqnarray}\label{mequ3}
|<\nabla \widehat{\mathfrak{m}}_{\alpha}(\xi),\xi>|&=&\left|{\frac{\Gamma\left(\frac{d}{2}+\alpha\right)}{
\pi^{\frac{1}{2}}\Gamma\left(\frac{d-1}{2}+\alpha\right)}
\int_{-1}^{1}e^{-2\pi i s|\xi|}(-2\pi i s|\xi|)(1-s^2)^{\frac{d-3}{2}+\alpha}ds}\right|
\nonumber\\
&=&\left|\frac{\Gamma\left(\frac{d}{2}+\alpha\right)}{
\pi^{\frac{1}{2}}\Gamma\left(\frac{d-1}{2}+\alpha\right)}
\int_{-1}^1e^{-2\pi i s|\xi|}\frac{d}{ds}\left(
s(1-s^2)^{\frac{d-3}{2}+\alpha}
\right)ds
\right|\nonumber\\
&\leq&C_{\alpha} d^{\frac12}\int_0^1\left|
\frac{d}{ds}\left(
s(1-s^2)^{\frac{d-3}{2}+\alpha}
\right)
\right|ds\leq C_{\alpha}.
\end{eqnarray}

Let $a_n=2^n$ and $U=\{2^{-k}m:m\in\mathbb{Z}\}\cap\{2^n:n\in\mathbb{Z}\}$.
Then $U_n=[a_n,a_{n+1})\cap U=\{2^n\}$.
Set $T_tf=A^{\alpha}_tf-P_tf$.
It is enough to prove
\begin{equation}\label{equation001}
\left\|\sup_{n\in\mathbb{Z}}|T_{2^n}f|\right\|_{L^p(\mathbb{R}^{d})}
\leq C_p\|f\|_{L^p(\mathbb{R}^{d})},
\end{equation}
for $1<p\leq \infty$.

It is easy to check the operators $P_t$ satisfy condition (i).
For $1<p\leq\infty$, condition (ii) follows since
$$
\left\|\sup_{t\in U_n}|T_tf|\right\|_{L^p(\mathbb{R}^{d})}
=\|T_{2^n}f\|_{L^p(\mathbb{R}^{d})}
\leq 2\|f\|_{L^p(\mathbb{R}^{d})}.
$$
It remains to  verify condition (iii) for us.

Denote $L=1/\sqrt{d}$. By {Plancherel's} theorem and (\ref{mequ1}), (\ref{mequ2}), we obtain
\begin{eqnarray*}
&&\left\|\left(\sum_{n\in\mathbb{Z}}
|T_{2^n}S_{j+n}f|^2\right)^{\frac12}
\right\|^2_{L^2(\mathbb{R}^d)}
=\int_{\mathbb{R}^d}\sum_{n\in\mathbb{Z}}
\left|T_{2^n}S_{j+n}f(x)\right|^2dx\\
&=&\int_{\mathbb{R}^d}\sum_{n\in\mathbb{Z}}\left(\widehat{\mathfrak{m}}_{\alpha}(2^n\xi)-
e^{-2\pi2^{n}L|\xi|}\right)^2\\
&&\left(e^{-2\pi2^{n+j}L|\xi|}-e^{-2\pi2^{n+j-1}L|\xi|}\right)^2
|\widehat{f}(\xi)|^2d\xi\\
&\lesssim &2^{-|j|}\int_{\mathbb{R}^d}\sum_{n\in\mathbb{Z}}\min\{2^nL|\xi|,(2^nL|\xi|)^{-1}\}|\widehat{f}(\xi)|^2d\xi\\
&\lesssim & 2^{-|j|}\|f\|_{L^{2}(\mathbb{R}^{d})}^2
\end{eqnarray*}

\section{The proof of Theorem \ref{TH2}}
Observe that
\begin{equation*}
M^{\alpha}f(x)\leq \lim_{k\rightarrow\infty}\sup_{m\in \mathbb{Z}}
\left| A_{2^{-k}m}^{\alpha}f(x)\right|.
\end{equation*}
Thus, it is enough to prove
\begin{equation}\label{lisanbds1}
\left\|\sup_{m\in \mathbb{Z}}
\left|A_{2^{-k}m}^{\alpha}f\right|\right\|_{L^p(\mathbb{R}^{d})}
\leq C_p\|f\|_{L^p(\mathbb{R}^{d})}
\end{equation}
for $\frac32<p\leq 2$.

Set $H_tf=A_{2^n}^{\alpha}f$ for $2^n\leq t<2^{n+1}$
and take $T_t=A_{t}^{\alpha}-H_t$.
It follows from Theorem \ref{T1} that we have
\begin{equation*}
\left\|\sup_{t>0}H_tf\right\|_{L^p(\mathbb{R}^{d})}=
\left\|\sup_{n\in \mathbb{Z}}A_{2^n}^{\alpha}f\right\|_{L^p(\mathbb{R}^{d})}
\leq C_p\|f\|_{L^p(\mathbb{R}^{d})},
\end{equation*}
for $1<p\leq\infty$.
Thus inequality (\ref{lisanbds1}) follows from
\begin{equation}\label{lisanbds11}
\left\|\sup_{m\in \mathbb{Z}}
\left|T_{2^{-k}m}f\right|\right\|_{L^p(\mathbb{R}^{d})}
\leq C_p\|f\|_{L^p(\mathbb{R}^{d})}
\end{equation}
for $\frac32<p\leq 2$.

We will use Proposition \ref{Pro1} to prove inequality (\ref{lisanbds11}).
Let $U=[2^{-k}m:m\in \mathbb{Z})$ and $a_n=2^n$.
Then we have
\begin{equation*}
U_n=[a_n,a_{n+1})\cap U=\left\{
2^n+2^{-k}m:0\leq m<2^{n+k}
\right\}.
\end{equation*}
By definition, we have
\begin{equation*}
\left\|\sup_{t\in U_n}H_tf\right\|_{L^p(\mathbb{R}^{d})}=
\left\|M_{2^n}^{\alpha}f\right\|_{L^p(\mathbb{R}^{d})}
\leq \|f\|_{L^p(\mathbb{R}^{d})},
\end{equation*}
for $1<p\leq\infty$. Thus, we obtain condition (i).

Next, we try to prove $T_t$ satisfies with condition (ii). That is
\begin{equation*}
\left\|\sup_{t\in U_n}|T_tf|\right\|_{L^p(\mathbb{R}^{d})}
\leq C_p\|f\|_{L^p(\mathbb{R}^{d})}
\end{equation*}
for $\frac32<p\leq\infty$.
By {Lemma} \ref{keyingredient}, it follows that
\begin{equation*}
\sup_{2^n\leq t<2^{n+1}}\left|T_tf\right|
\leq 2^{\frac12}\sum_{l=0}^{n+k}
\left(
\sum_{s=0}^{2^l-1}\left|A^{\alpha}_{2^n+2^{n-l}(s+1)}f-
A^{\alpha}_{2^n+2^{n-l}s}f
\right|^{2}
\right)^{\frac12}.
\end{equation*}
Therefore, it is enough to  prove
\begin{equation}\label{pbig32}
\left\|\sum_{l=0}^{n+k}
\left(
\sum_{s=0}^{2^l-1}\left|A^{\alpha}_{2^n+2^{n-l}(s+1)}f-
A^{\alpha}_{2^n+2^{n-l}s}f
\right|^{2}
\right)^{\frac12}\right\|_{L^p\left(\mathbb{R}^{d}\right)}
\leq C_p\left\|f\right\|_{L^p\left(\mathbb{R}^{d}\right)},
\end{equation}
for $\frac32<p\leq\infty$.

We will try to estimate
\begin{equation*}
\left\|
\left(
\sum_{s=0}^{2^l-1}
\left|A^{\alpha}_{2^n+2^{n-l}(s+1)}f-A^{\alpha}_{2^n+2^{n-l}s}f
\right|^2\right)^{\frac12}
\right\|_{L^p(\mathbb{R}^{d})}.
\end{equation*}
When $p=1$, using triangle inequality, we have
\begin{eqnarray*}
&&\left\|\left(
\sum_{s=0}^{2^l-1}
\left|A^{\alpha}_{2^n+2^{n-l}(s+1)}f-A^{\alpha}_{2^n+2^{n-l}s}f
\right|^2\right)^{\frac12}\right\|_{L^1(\mathbb{R}^{d})}\\
&\leq&
\left\|
\sum_{s=0}^{2^l-1}
\left|A^{\alpha}_{2^n+2^{n-l}(s+1)}f-A^{\alpha}_{2^n+2^{n-l}s}f
\right|\right\|_{L^1(\mathbb{R}^{d})}\leq 2^{l+1}
\left\|f\right\|_{L^1(\mathbb{R}^{d})}.
\end{eqnarray*}
When $p=2$, by inequality (\ref{mequ3}) and {the} Plancherel theorem, we obtain
\begin{eqnarray*}
&&\left\|\left(
\sum_{s=0}^{2^l-1}
\left|A^{\alpha}_{2^n+2^{n-l}(s+1)}f-A^{\alpha}_{2^n+2^{n-l}s}f
\right|^2\right)^{\frac12}\right\|_{L^2(\mathbb{R}^{d})}\\
&=&\left(\int_{\mathbb{R}^{d}}
\sum_{s=0}^{2^l-1}\left(
\widehat{\mathfrak{m}}_{\alpha}\left((2^n+2^{n-l}(s+1))\xi \right)
\right.\right.\\
&&\left.\left.-\widehat{\mathfrak{m}}_{\alpha}\left((2^n+2^{n-l}s)\xi \right)\right)^2
|\widehat{f}(\xi)|^2
d\xi \right)^{\frac12}\\
&\lesssim&\left(
\int_{\mathbb{R}^{d+1}}\sum_{s=0}^{2^l-1}\left|\frac{2^{-l}}{1+2^{-l}s}\right|^2\widehat{f}(\xi)|^2d\xi
\right)^{\frac12}\\
&\lesssim& 2^{-\frac{l}{2}}\|f\|_{L^2(\mathbb{R}^{d})}.
\end{eqnarray*}
By interpolation, we have
\begin{equation*}
\left\|\left(\sum_{s=0}^{2^l-1}
\left|A^{\alpha}_{2^n+2^{n-l}(s+1)}f-A^{\alpha}_{2^n+2^{n-l}s}f
\right|^2\right)^{\frac12}\right\|_{L^p(\mathbb{R}^{d})}
\lesssim 2^{l\theta}2^{-\frac{l(1-\theta)}{2}}\|f\|_{L^p(\mathbb{R}^{d})},
\end{equation*}
where $0\leq\theta\leq1$ and $\frac1p=\frac{\theta}{1}+\frac{1-\theta}{2}$.
Therefore when $p>\frac32$, we have $\delta=\frac{1}{2}-\frac{3}{2}\theta>0$.
It follows that
\begin{equation*}
\left\|\left(\sum_{s=0}^{2^l-1}
\left|A^{\alpha}_{2^n+2^{n-l}(s+1)}f-A^{\alpha}_{2^n+2^{n-l}s}f
\right|^2\right)^{\frac12}\right\|_{L^p(\mathbb{R}^{d})}
\lesssim 2^{-\delta l}\|f\|_{L^p(\mathbb{R}^{d})}.
\end{equation*}
Thus we obtain inequality (\ref{pbig32}) for $\frac32<p\leq \infty$.
Then, we have condition (ii).

At last, we consider condition (iii).
Using {Lemma} \ref{keyingredient} again, we obtain
\begin{eqnarray*}
&&\sup_{t\in U_n}\left|T_tS_{j+n}f(x)\right|\\
&\lesssim& \sum_{l=0}^{n+k}\left(
\sum_{s=0}^{2^l-1}\left|
A^{\alpha}_{2^n+2^{n-l}(s+1)}S_{j+n}f(x)-
A^{\alpha}_{2^n+2^{n-l}s}S_{j+n}f(x)
\right|^2
\right)^{\frac12}
\end{eqnarray*}
It follows that
\begin{eqnarray*}
&&\left\|\sum_{n\in \mathbb{Z}}
\left(
\sup_{t\in U_n}\left|T_tS_{j+n}f\right|^2
\right)^{\frac12}
\right\|_{L^2(\mathbb{R}^{d})}\\
&\lesssim&\left\|
\left\{
\sum_{n\in \mathbb{Z}}\left[
\sum_{l=0}^{n+k}\left(
\sum_{s=0}^{2^l-1}\left|
A^{\alpha}_{2^n+2^{n-l}(s+1)}S_{j+n}f-
A^{\alpha}_{2^n+2^{n-l}s}S_{j+n}f
\right|^2
\right)^{\frac12}
\right]^2
\right\}^{\frac12}
\right\|_{L^2(\mathbb{R}^{d})}\\
&\leq&\left\|
\sum_{l=0}^{\infty}\left(
\sum_{n\geq l-k}
\sum_{s=0}^{2^l-1}\left|
A^{\alpha}_{2^n+2^{n-l}(s+1)}S_{j+n}f-
A^{\alpha}_{2^n+2^{n-l}s}S_{j+n}f
\right|^2
\right)^{\frac12}
\right\|_{L^2(\mathbb{R}^{d})}
\end{eqnarray*}
Using triangle inequality and {the} Plancherel theorem, we deduce that
$$
\left\|\sum_{n\in \mathbb{Z}}
\left(
\sup_{t\in U_n}\left|T_tS_{j+n}f\right|^2
\right)^{\frac12}
\right\|_{L^2(\mathbb{R}^{d})}
$$
can be controlled by
\begin{eqnarray*}
&&\sum_{l=0}^{\infty}
\left(
\int_{\mathbb{R}^{d}}
\sum_{n\geq l-k}\sum_{s=0}^{2^l-1}\left(
\widehat{\mathfrak{\mathfrak{m}}}_{\alpha}\left((2^n+2^{n-l}(s+1))\xi \right)\right.\right.\\
&&-\left.\left.
\widehat{\mathfrak{m}}_{\alpha}\left((2^n+2^{n-l}s)\xi\right)
\right)^2
\left(e^{-2\pi2^{j+n+1}L|\xi|}-e^{-2\pi2^{j+n}L|\xi|}\right)^2
|\widehat{f}(\xi)|^2
d\xi
\right)^{\frac12}.
\end{eqnarray*}
For $0<\epsilon<1$,  by inequality (\ref{mequ3}), we have
\begin{eqnarray*}
&&\sum_{l=0}^{\infty}\sum_{n\geq l-k}\sum_{s=0}^{2^l-1}\left(
\widehat{\mathfrak{m}}_{\alpha}\left((2^n+2^{n-l}(s+1))\xi\right)\right.\\
&&-\left.
\widehat{\mathfrak{m}}_{\alpha}\left((2^n+2^{n-l}s)\xi\right)
\right)^2
\left(e^{-2\pi2^{j+n+1}L|\xi|}-e^{-2\pi2^{j+n}L|\xi|}\right)^2\\
&=&\sum_{l=0}^{\infty}\sum_{n\geq l-k}\sum_{s=0}^{2^l-1}\left(
\widehat{\mathfrak{m}}_{\alpha}\left((2^n+2^{n-l}(s+1))\xi\right)\right)-\left.
\widehat{\mathfrak{m}}_{\alpha}\left((2^n+2^{n-l}s)\xi\right)
\right)^{2-2\epsilon}\\
&&\times\left(
\widehat{\mathfrak{m}}_{\alpha}\left((2^n+2^{n-l}(s+1))\xi\right)-
\widehat{\mathfrak{m}}_{\alpha}\left((2^n+2^{n-l}s)\xi\right)
\right)^{2\epsilon}\\
&&\times\left(e^{-2\pi2^{j+n+1}L|\xi|}-e^{-2\pi2^{j+n}L|\xi|}\right)^2\\
&\lesssim&\sum_{l=0}^{\infty}
\sum_{n\geq l-k}\sum_{s=0}^{2^l-1}
\left(\frac{2^{-l}}{1+2^{-l}s}\right)^{2-2\epsilon}
2^{-\epsilon|j|}\min\left\{(2^nL|\xi|)^{-\epsilon},\left(2^nL|\xi|\right)^{\epsilon}\right\}\\
&\lesssim& 2^{-\epsilon|j|}.
\end{eqnarray*}
Thus, we get
\begin{equation*}
\left\|\sum_{n\in \mathbb{Z}}
\left(
\sup_{t\in U_n}\left|T_tS_{j+n}f\right|^2
\right)^{\frac12}
\right\|_{L^2(\mathbb{R}^{d})}\lesssim
2^{-\epsilon|j|}
\|f\|_{L^2(\mathbb{R}^{d})}.
\end{equation*}
Thus we have proved Theorem \ref{TH2}.

\section*{Declarations}
 The research was supported by the
Hebei Province introduced overseas student support projects
 (Grant Nos.C20190365) and Hebei Province Provincial Universities Basic Research Project Funding(Grant Nos. ZQK202305).

\subsection*{Acknowledgment}The authors would like to express their gratitude to the anonymous referees for their valuable corrections and suggestions, which
improve their original manuscript.

\end{document}